\documentclass[11pt]{article}
\usepackage[a4paper,margin=2.4cm]{geometry}
\usepackage{amsmath,amssymb,amsthm,bm}
\usepackage{booktabs}
\usepackage{array}
\usepackage{graphicx}
\usepackage[hidelinks]{hyperref}
\usepackage{enumitem}
\usepackage{float}
\newtheorem{theorem}{Theorem}[section]
\newtheorem{proposition}[theorem]{Proposition}
\newtheorem{lemma}[theorem]{Lemma}

\newtheorem{remark}[theorem]{Remark}
\theoremstyle{definition}

\newcommand{\St}{\mathrm{St}}
\newcommand{\skw}{\mathrm{skew}}
\newcommand{\symm}{\mathrm{sym}}
\newcommand{\R}{\mathbb{R}}
\newcommand{\tr}{\mathrm{tr}}
\newcommand{\grad}{\mathrm{grad}}
\newcommand{\norm}[1]{\left\lVert #1\right\rVert}
\newcounter{algc}[section]
\renewcommand{\thealgc}{\thesection.\arabic{algc}}
\newenvironment{algobox}[2]{\begin{center}\begin{minipage}{0.99\textwidth}\hrule\vspace{4pt}%
\refstepcounter{algc}\textbf{Algorithm \thealgc}\ \ (#1)\label{#2}\par\vspace{3pt}\hrule\vspace{4pt}\small}%
{\vspace{3pt}\hrule\end{minipage}\end{center}}
\title{\bf Givens Rotations for Stiefel Manifold Optimization}
\author{Xin Xu\thanks{School of Mathematics and Statistics, Shanxi University, Taiyuan, China. Email:xustonexin@163.com}}
\date{\today}
\begin{document}
\maketitle

\begin{abstract}
\noindent
We study coordinate descent for the Stiefel-constrained least-squares problem, in which the unknown matrix has
orthonormal columns. A coordinate is a Givens rotation of two \emph{rows} of $X$. Along the circle traced by that rotation the objective is a degree-two
trigonometric polynomial with five $O(1)$-computable coefficients, so its exact minimizer is a root of an explicit
quartic in $\tan(\theta/2)$: no step size, line search, or tuning parameter is needed. In the isotropic case
$A^{\top}A=\mu I$, the quartic reduces to the classical Kogbetliantz angle, and the one-step Newton angle is the tangent
of that exact angle. The pair derivative $\theta_{ij}$ along a rotation is an entry of the KKT residual; the rotations
span the tangent space, so stationarity is exactly the vanishing of all $\theta_{ij}$. Because every rotation is orthogonal, the iterates stay on the manifold exactly -- no retraction, no Cayley transform,
no re-orthogonalization -- and the sweep is monotone with stationary limit points. Preliminary numerical results demonstrate the effectiveness of the proposed algorithm.

\end{abstract}

\section{Introduction}\label{sec:intro}

We consider the constrained least-squares problem
\begin{equation}\label{eq:prob}
\min_{X\in\St(n,p)} f(X)=\tfrac12\norm{AX-B}_F^2,
\end{equation}
where $A\in\R^{m\times n},\ B\in\R^{m\times p},\ m\ge n\ge p$, $\St(n,p)=\{X\in\R^{n\times p}:X^{\top}X=I_p\}$ is the Stiefel manifold. Such problems arise when the unknown is an orthonormal frame rather than an arbitrary matrix. Examples include the orthogonal Procrustes problem, polar decomposition, subspace and principal-component tracking, and network layers whose weights are constrained to be orthogonal. The difficulty is that the constraint set is a nonconvex manifold: each iterate must make descent while preserving orthogonality, either exactly or asymptotically.

Existing methods for solving \eqref{eq:prob} can be roughly grouped into the following families, which are not mutually exclusive. \emph{(a) Retraction-based Riemannian methods.} The Riemannian treatment of orthogonality constraints originates in the geometry of Edelman, Arias, and Smith~\cite{edelman1998} and the monograph of Absil, Mahony, and Sepulchre~\cite{absil2008}. A tangent direction is computed at the current iterate, and a retraction maps the step back to $\St(n,p)$. First-order variants use Riemannian steepest descent or conjugate gradients. Second-order variants include adaptive quadratically regularized Newton methods~\cite{hu2018}, Riemannian Broyden and BFGS quasi-Newton methods~\cite{huang2015,huang2018}, and a Riemannian proximal Newton method for composite objectives~\cite{si2024}. Efficient retractions and vector transports on the Stiefel manifold are discussed in~\cite{liu2020}. \emph{(b) Feasible Cayley-transform methods.} A second strand keeps every iterate orthogonal by construction, using the Cayley transform of a skew-symmetric generator instead of a projection~\cite{wen2013}. Columnwise and parallelizable updates based on this idea are developed in~\cite{gao2019}. The Cayley transform also serves as an efficient retraction within family~(a). \emph{(c) Projection and block-coordinate methods.} The framework in~\cite{gao2018} combines a gradient-reduction step with a correction step. The framework includes gradient reflection, gradient projection, and columnwise block coordinate descent. Riemannian subgradient-type methods for weakly convex objectives over $\St(n,p)$ are analyzed in~\cite{li2021}. A recent review surveys proximal-gradient and related nonsmooth methods on the Stiefel manifold~\cite{chen2024}. Riemannian coordinate descent with fixed stepsizes or linearized directions is studied in~\cite{han2024}. In contrast, the present work solves the coordinate subproblem exactly rather than approximating it. \emph{(d) Classical coordinate rotations.} Givens–Jacobi rotations underlie the Kogbetliantz and Hestenes one-sided Jacobi schemes for the polar factor \cite{kogbetliantz1955,hestenes1958,golubvanloan}. The present method follows this coordinate view. It is also akin to the Kaczmarz step \cite{kaczmarz1937}: both are local updates, in that each step acts on only a small part of the current iterate or on only a few equations, respectively.

\paragraph{The Givens rotation.} The elementary move of this paper is the Givens rotation from
numerical linear algebra: a one-parameter orthogonal transformation that mixes only two rows of $X$.
Its construction is given in \S\ref{sec:givens}; three features motivate the method that follows.
First, feasibility is preserved exactly: the rotation is orthogonal for every angle, so the updated
iterate lies on $\St(n,p)$ without any retraction or re-orthogonalization. Second, the move is local:
only rows $i$ and $j$ are combined, and the residual and gradient are refreshed from two columns of
$A$. Third, the coordinate subproblem can be solved exactly: along the circle traced by the rotation,
the objective is a degree-two trigonometric polynomial whose minimizer is obtained in closed form,
rather than by a truncated step.

These rotations are the only moves of the resulting method, and along each the restricted objective is minimized exactly. The exact minimizer is a root of an explicit quartic in $\tan(\theta/2)$, and when
$A^{\top}A=\mu I$ this quartic degenerates to the Kogbetliantz angle. The resulting iteration is monotone, every limit point is stationary, and every iterate is exactly feasible. The arithmetic cost is analyzed in \S\ref{sec:cost}: a pair costs $O(1/n)$ of a gradient
\eqref{eq:paircost}, and a sweep consists of $\frac{n(n-1)}{2}$ pairs, i.e.\ $\Theta(n)$ gradient-equivalents.
Thus, exactness of a single coordinate does not make a sweep fast. \S\ref{sec:exp} measures what remains: the rate is geometric, with a constant determined by the conditioning of $A$.

\paragraph{Contributions.}
\begin{enumerate}[label=(\roman*),leftmargin=1.6em]
\item The coordinate derivative $f'(0)=2[\skw(GX^{\top})]_{ji}$ for the rotation of rows $i,j$, together with a
proof that all of them vanish iff $X$ is stationary (Propositions~\ref{prop:res},~\ref{prop:stat};
Lemma~\ref{lem:span}).
\item The restricted objective as a degree-two trigonometric polynomial with $O(1)$-computable coefficients, whose exact
minimizer is a root of an explicit quartic in $\tan(\theta/2)$ (Theorem~\ref{thm:quartic}); for $A^{\top}A=\mu I$ it
degenerates to the Kogbetliantz angle, and the Newton angle is the tangent of that exact angle
(Theorem~\ref{thm:iso}).
\item A monotone algorithm with stationary limit points (Theorem~\ref{thm:conv}), exactly feasible at every iterate, at
$\Theta(mp)$ per pair and without forming a gradient (\S\ref{sec:cost}).
\item Verification of the closed forms to machine precision, and a convergence experiment that separates what the exact
step guarantees from what the conditioning of $A$ controls (\S\ref{sec:exp}).
\end{enumerate}

\section{Setting and notation}
Let $e_i\in\R^{n\times 1}$ denote the $i$-th standard basis vector, i.e., the vector whose $i$-th entry is one and whose other entries are zero. For any matrix $Y$, $Y_{k,:}$ denotes its $k$-th \emph{row} and $Y_{:,k}$ its $k$-th \emph{column}. In particular,
$X_{i,:}=e_i^{\top}X$ for the $i$-th row of $X$ (a vector in $\R^{p}$), $G=\nabla f(X)=A^{\top}R$ where $R=AX-B$ is the residual.

For matrices,
$\langle P,Q\rangle=\tr(P^{\top}Q)$ is the Frobenius inner product, with $\norm{P}_F^2=\langle P,P\rangle$.
The tangent space to $\St(n,p)$ at $X$ is
\begin{equation}\label{eq:tangent}
T_X\St(n,p)=\{V\in\R^{n\times p}:X^{\top}V+V^{\top}X=0\},
\end{equation}
that is, $X^{\top}V$ is skew.

The Riemannian gradient reads
\begin{equation}
\grad f(X)=G-X\,\symm(X^{\top}G),\qquad \symm(M)=\tfrac12(M+M^{\top}),
\label{eq:rgrad}
\end{equation}
and $X$ is stationary iff $\grad f(X)=0$, i.e.\ the Euclidean gradient has no tangent component \cite{edelman1998,absil2008}. We use the row-pair convention
$1\le i<j\le n$ and set
\begin{equation}
S(X):=\skw(GX^{\top})\in\R^{n\times n},\qquad \skw(M)=\tfrac12(M-M^{\top}).
\label{eq:S}
\end{equation}
All floating-point counts are expressed in units of one full gradient, $2mnp$ flops.

\section{The Givens coordinate system}\label{sec:givens}
\subsection{The Givens rotation}\label{sec:givens-rot}
For a pair $(i,j)$ with $1\le i<j\le n$, let $E=\operatorname{span}\{e_i,e_j\}$ and define
\begin{equation}\label{eq:MS}
M=e_ie_i^{\top}+e_je_j^{\top},\qquad
S_{ij}=e_je_i^{\top}-e_ie_j^{\top},
\end{equation}
where $M$ is the orthogonal projector onto $E$ and $S_{ij}$ is the infinitesimal generator of the
one-parameter rotation group on $E$. 
\begin{proposition}\label{property}
	From $e_{i}^{\top}e_{j}=\delta_{ij}$, where $\delta_{ij}$ is the Kronecker delta, we have the following properties
	\begin{itemize}
		\item $M^2=(e_ie_i^{\top}+e_je_j^{\top})(e_ie_i^{\top}+e_je_j^{\top})=M,\quad MS_{ij}=(e_ie_i^{\top}+e_je_j^{\top})(e_je_i^{\top}-e_ie_j^{\top})=S_{ij};$
		\item $S_{ij}=e_je_i^{\top}-e_ie_j^{\top}=-S_{ji},\quad  S_{ij}^2=(e_je_i^{\top}-e_ie_j^{\top})(e_je_i^{\top}-e_ie_j^{\top})=-M$;
		\item $S_{ij}e_{i}=(e_je_i^{\top}-e_ie_j^{\top})e_i=e_{j},\quad  S_{ij}e_{j}=(e_je_i^{\top}-e_ie_j^{\top})e_j=-e_{i}$, i.e., in the basis $(e_i,e_j)$, $S_{ij}$ is represented by the matrix
		\begin{equation}\label{equ:SIJM}
		J_{1}=\begin{pmatrix}
		0&-1\\ 1&0
		\end{pmatrix}.
		\end{equation} 
	\end{itemize}  
\end{proposition}
We now consider
\begin{equation}\label{equ:HIJ}
	H_{ij}(\theta):=\exp(\theta S_{ij})=\sum_{k\ge 0}\frac{\theta^k}{k!}S_{ij}^{k}.
\end{equation} 
It follows from Proposition \ref{property} that when $k=2m$ is even, $S_{ij}^{2m}=(S_{ij}^{2})^m=(-M)^m=(-1)^mM$; when $k=2m+1$ is odd, $S_{ij}^{2m+1}=(-1)^mMS_{ij}=(-1)^mS_{ij}$. Substituting these two cases into equation \eqref{equ:HIJ} gives
\begin{align}\label{HIJI}
\begin{aligned}
	H_{ij}(\theta)&=I+\Big(\sum_{m\ge 1}\frac{(-1)^m\theta^{2m}}{(2m)!}\Big)M+\Big(\sum_{m\ge 0}\frac{(-1)^m\theta^{2m+1}}{(2m+1)!}\Big)S_{ij}\\
	&=I+(\cos\theta-1)M+\sin\theta S_{ij}.	
\end{aligned}
\end{align}
Combining Proposition~\ref{property} and \eqref{HIJI} we have 
\begin{align}
	\begin{aligned}
	H_{ij}(\theta)e_{i}&=e_{i}+(\cos\theta-1)Me_{i}+\sin\theta S_{ij}e_{i}=\cos\theta e_{i}+\sin\theta e_{j},\\
	H_{ij}(\theta)e_{j}&=e_{j}+(\cos\theta-1)Me_{j}+\sin\theta S_{ij}e_{j}=\cos\theta e_{j}-\sin\theta e_{i},
	\end{aligned}
\end{align}
that is, in the basis $(e_{i},e_{j})$, $H_{ij}(\theta)$ is represented by the matrix
\begin{equation}\label{equ:HIJM}
	J_{2}=\begin{pmatrix}
	\cos\theta&-\sin\theta\\ \sin\theta&\cos\theta
	\end{pmatrix}.
\end{equation}
It is a
$2\times2$ rotation on $E$, and it has determinant $1$ and
$J_{2}^{\top}J_{2}=I$ for every $\theta$. Hence the map
$X\mapsto H_{ij}(\theta)X$ leaves $\St(n,p)$ invariant for every $\theta$; rows $i$ and $j$ are
replaced by
\begin{equation}\label{eq:circle}
X_{i,:}(\theta)=\big(H_{ij}(\theta)X\big)_{i,:}=\cos\theta\,X_{i,:}-\sin\theta\,X_{j,:},
X_{j,:}(\theta)=\big(H_{ij}(\theta)X\big)_{j,:}=\sin\theta\,X_{i,:}+\cos\theta\,X_{j,:}.
\end{equation}
The tangent vector to this circle at $\theta=0$ is
\begin{equation}\label{eq:V}
V_{ij}:=X'(0)=S_{ij}X=e_jX_{i,:}-e_iX_{j,:}\in\R^{n\times p};
\end{equation}
it lies in $T_X\St(n,p)$ since $S_{ij}$ is skew.

\subsection{Residual, curvature, and stationarity}\label{sec:coord-analysis}

\begin{proposition}[Residual and curvature of a Givens coordinate]\label{prop:res}
For every pair $(i,j)$, let $X(\theta)=H_{ij}(\theta)X$ and denote by $f'(\theta)$ the derivative of the objective along this circle. Then
\begin{equation}
\theta_{ij}:=f'(0)=\langle G,V_{ij}\rangle=X_{i,:}G_{j,:}^{\top}-X_{j,:}G_{i,:}^{\top}=2\,[\skw(GX^{\top})]_{ji},
\label{eq:res}
\end{equation}
and
\begin{equation}
f''_{ij}(0)=\norm{AV_{ij}}_F^2-\big(G_{i,:}X_{i,:}^{\top}+G_{j,:}X_{j,:}^{\top}\big).
\label{eq:curv}
\end{equation}
\end{proposition}
\begin{proof}
Set $X(\theta)=H_{ij}(\theta)X$, $R(\theta)=AX(\theta)-B$, so that $G(\theta)=A^{\top}R(\theta)\in\R^{n\times p}$.
Differentiating \eqref{HIJI} twice gives
\begin{equation*}
H'_{ij}(\theta)=-\sin\theta\,M+\cos\theta\,S_{ij},\qquad
H''_{ij}(\theta)=-\cos\theta\,M-\sin\theta\,S_{ij},
\end{equation*}
and hence $H'_{ij}(0)=S_{ij}$, $H''_{ij}(0)=-M$. The tangent field at zero is
$X'(0)=H'_{ij}(0)X=V_{ij}$ by \eqref{eq:V}, and
\[
V_{ij}^{\top}V_{ij}=X_{i,:}^{\top}X_{i,:}+X_{j,:}^{\top}X_{j,:},
\]
while $X''(0)=-MX=-(e_iX_{i,:}+e_jX_{j,:})$.

\emph{First derivative.} Since $R'(\theta)=AX'(\theta)=AH'_{ij}(\theta)X$ and
$f(\theta)=\tfrac12\norm{R(\theta)}_F^2$,
\[
f'(\theta)=\langle R(\theta),R'(\theta)\rangle
=\langle AH'_{ij}(\theta)X,R(\theta)\rangle.
\]
At $\theta=0$, $X'(0)=H'_{ij}(0)X=S_{ij}X=V_{ij}$, so $R'(0)=AV_{ij}$ and, using
$\langle AV_{ij},R\rangle=\langle V_{ij},A^{\top}R\rangle$,
\[
f'(0)=\langle V_{ij},G\rangle=\langle G,V_{ij}\rangle.
\]
With $V_{ij}$ as in \eqref{eq:V},
\[
\begin{aligned}
\langle G,V_{ij}\rangle
&=\tr\big(G^{\top}(e_jX_{i,:}-e_iX_{j,:})\big)\\
&=\tr(X_{i,:}G^{\top}e_j)-\tr(X_{j,:}G^{\top}e_i)\\
&=X_{i,:}G_{j,:}^{\top}-X_{j,:}G_{i,:}^{\top}.
\end{aligned}
\]
Moreover $(GX^{\top})_{ji}=G_{j,:}X_{i,:}^{\top}=X_{i,:}G_{j,:}^{\top}$ and
$(GX^{\top})_{ij}=G_{i,:}X_{j,:}^{\top}=X_{j,:}G_{i,:}^{\top}$, whence
\[
X_{i,:}G_{j,:}^{\top}-X_{j,:}G_{i,:}^{\top}
=(GX^{\top})_{ji}-(GX^{\top})_{ij}
=2\,[\skw(GX^{\top})]_{ji},
\]
which establishes \eqref{eq:res}.

\emph{Second derivative.} Differentiating $f'(\theta)=\langle R(\theta),R'(\theta)\rangle$ once more yields
\[
f''(\theta)=\norm{R'(\theta)}_F^2+\langle R(\theta),R''(\theta)\rangle
=\norm{AH'_{ij}(\theta)X}_F^2+\langle AH''_{ij}(\theta)X,R(\theta)\rangle.
\]
At $\theta=0$ the first term equals $\norm{AV_{ij}}_F^2$. For the second, $H''_{ij}(0)=-M$ and
\[
MX=e_ie_i^{\top}X+e_je_j^{\top}X=e_iX_{i,:}+e_jX_{j,:},
\]
so $AMX=A_{:,i}X_{i,:}+A_{:,j}X_{j,:}$. Since $A_{:,k}^{\top}R=e_k^{\top}A^{\top}R=e_k^{\top}G=G_{k,:}$,
the Frobenius inner product gives
\[
\begin{aligned}
\langle AMX,R\rangle
&=\langle A_{:,i}X_{i,:},R\rangle+\langle A_{:,j}X_{j,:},R\rangle\\
&=\operatorname{tr}(X_{i,:}^{\top}A_{:,i}^{\top}R)+\operatorname{tr}(X_{j,:}^{\top}A_{:,j}^{\top}R)\\
&=(A_{:,i}^{\top}R)X_{i,:}^{\top}+(A_{:,j}^{\top}R)X_{j,:}^{\top}\\
&=G_{i,:}X_{i,:}^{\top}+G_{j,:}X_{j,:}^{\top}.
\end{aligned}
\]
Therefore
\[
f''(0)=\norm{AV_{ij}}_F^2-\langle AMX,R\rangle
=\norm{AV_{ij}}_F^2-(G_{i,:}X_{i,:}^{\top}+G_{j,:}X_{j,:}^{\top}),
\]
which is \eqref{eq:curv}.
\end{proof}

\begin{remark}[The residual is a KKT residual]\label{rem:kkt}
$\theta_{ij}$ measures how far the pair violates the KKT condition, and by Proposition~\ref{prop:stat} all of them
vanish iff $X$ is stationary. A residual divided by the curvature $f''_{ij}(0)$ of the same coordinate gives a length
with no free parameter; the quartic of Theorem~\ref{thm:quartic} is that length taken globally. The natural matrix of
residuals is the $n\times n$ matrix $\skw(GX^{\top})$ and \emph{not} $X^{\top}G\in\R^{p\times p}$; the two carry the
same information only at a stationary point, and only the former indexes the Givens coordinates.
\end{remark}
\begin{remark}[Circle versus geodesic]\label{rem:geo}
The second derivative \eqref{eq:curv} is the one along the \emph{circle} \eqref{eq:circle}, which is not a geodesic; it
differs from the Riemannian Hessian along the same direction by a second-fundamental-form term. A one-dimensional Newton
step on $\theta$ must use \eqref{eq:curv}, not the Riemannian Hessian. In particular \eqref{eq:curv} can be, and for
non-quadratic losses often is, \emph{negative}, in which case no Newton angle exists.
\end{remark}

\begin{lemma}[The rotations span the tangent space]\label{lem:span}
For every skew $\Omega\in\R^{n\times n}$, $\Omega X\in T_X\St(n,p)$; conversely every $V\in T_X\St(n,p)$ admits a skew
$\Omega$ with $\Omega X=V$. Consequently $\mathrm{span}\{V_{ij}\}_{i<j}=T_X\St(n,p)$.
\end{lemma}
\begin{proof}
If $\Omega^{\top}=-\Omega$ then $(\Omega X)^{\top}X=X^{\top}\Omega^{\top}X=-X^{\top}\Omega X$, so
$X^{\top}(\Omega X)$ is skew, which is precisely the tangency condition. For the converse, let $V\in T_X\St$, i.e.
$X^{\top}V$ is skew. Decompose
$V=X(X^{\top}V)+X_\perp(X_\perp^{\top}V)$ with $X_\perp$ an orthonormal basis of the orthogonal complement. Set
$W=X^{\top}V$, $C=X_\perp^{\top}V$ and
$\Omega=XWX^{\top}+X_\perp CX^{\top}-XC^{\top}X_\perp^{\top}$, which is skew; then $\Omega X=XW+X_\perp C=V$ since
$X^{\top}X=I$ and $X_\perp^{\top}X=0$. Finally $\{S_{ij}\}_{i<j}$ spans the skew matrices, so their images span the
image of the whole skew space, which is $T_X\St$ by the first part. (For $n\ge p+2$ the number of pairs exceeds
$\dim\St=np-p(p+1)/2$, so the coordinate system is redundant; at $n=p$ and $n=p+1$ the pairs are exactly determined.)
\end{proof}

\begin{proposition}[Stationarity]\label{prop:stat}
$X$ is stationary for \eqref{eq:prob} iff $\theta_{ij}=0$ for all pairs, iff $S(X)=0$.
\end{proposition}
\begin{proof}
$\grad f(X)=0$ iff $\langle G,V\rangle=0$ for all $V\in T_X\St$ (the metric is the Euclidean one). By
Lemma~\ref{lem:span} the latter holds iff $\langle G,V_{ij}\rangle=0$ for all pairs, i.e. iff all $\theta_{ij}$ vanish,
which by \eqref{eq:res} is equivalent to $\skw(GX^{\top})=0$.
\end{proof}

\section{Exact minimization of the coordinate subproblem}
\subsection{Structure of the restricted objective}
Denote by $c=\cos\theta$, $s=\sin\theta$ and introduce the $O(1)$ pair constants
\begin{equation}
\begin{aligned}
&\alpha=\norm{AMX}_F^2,\qquad \beta=\langle AMX,AV_{ij}\rangle,\qquad \gamma=\norm{AV_{ij}}_F^2,\\
&\rho=\langle R,AMX\rangle,\qquad \sigma=\langle R,AV_{ij}\rangle=\theta_{ij}.
\end{aligned}
\label{eq:const}
\end{equation}
Using $AH_{ij}(\theta)X-B=R+(c-1)\,AMX+s\,AV_{ij}$, expanding the square in objective function \eqref{eq:prob} gives the following exact statement.

\begin{theorem}[Degree-two trigonometric polynomial]\label{thm:trig}
For every pair,
\begin{equation}
f(\theta)=f(X)+\tfrac12\Big[(c-1)^2\alpha+s^2\gamma+2(c-1)s\,\beta+2(c-1)\rho+2s\sigma\Big],
\label{eq:ftrig}
\end{equation}
\begin{equation}
\begin{aligned}
f'(\theta)&=-s\rho+c\sigma-\alpha s(c-1)+\beta(2c^2-c-1)+\gamma cs,\\
f''(\theta)&=-c\rho-s\sigma-\alpha(1-c)+\beta s(1-4c)+\gamma(c^2-s^2),\qquad
f''(0)=\gamma-\rho .
\end{aligned}
\label{eq:fprime}
\end{equation}
The five scalars \eqref{eq:const} determine $f$ on the whole circle, so $f(\theta)$, $f'(\theta)$ and hence the minimizer
can be evaluated at $O(1)$ cost once $\alpha,\beta,\gamma,\rho,\sigma$ are known; the latter cost $\Theta(mp)$.
\end{theorem}
\begin{proof}
Set $P=AMX$ and $Q=AV_{ij}$; both are fixed $m\times p$ matrices, independent of $\theta$. Since
$H_{ij}(\theta)X=X+(c-1)MX+s\,S_{ij}X$ and $S_{ij}X=V_{ij}$, write $a=c-1$, $b=s$ and obtain
\[
R(\theta)=AX(\theta)-B=R+a\,P+b\,Q.
\]

\emph{Restricted objective.} Expanding the squared Frobenius norm over the three summands gives the six pairwise
terms
\[
\begin{aligned}
\norm{R+aP+bQ}_F^2
&=\norm{R}_F^2+a^2\norm{P}_F^2+b^2\norm{Q}_F^2\\
&\quad+2a\langle R,P\rangle+2b\langle R,Q\rangle+2ab\langle P,Q\rangle.
\end{aligned}
\]
With the five constants \eqref{eq:const}, namely $\alpha=\norm{P}_F^2$, $\gamma=\norm{Q}_F^2$,
$\beta=\langle P,Q\rangle$, $\rho=\langle R,P\rangle$, $\sigma=\langle R,Q\rangle$, and
$f(X)=\tfrac12\norm{R}_F^2$, this is
\[
f(\theta)=f(X)+\tfrac12\big[a^2\alpha+b^2\gamma+2ab\beta+2a\rho+2b\sigma\big],
\]
which is \eqref{eq:ftrig} after substituting $a=c-1$, $b=s$.

\emph{First derivative.} Differentiating with $c'=-s$ and $s'=c$, the five nonconstant terms contribute
\[
\begin{aligned}
\tfrac12[(c-1)^2\alpha]'&=-\alpha s(c-1),\\
\tfrac12[s^2\gamma]'&=\gamma sc,\\
\tfrac12[2(c-1)s\beta]'&=\beta\big[c(c-1)-s^2\big]=\beta(2c^2-c-1),\\
\tfrac12[2(c-1)\rho]'&=-s\rho,\\
\tfrac12[2s\sigma]'&=c\sigma,
\end{aligned}
\]
where the third line uses $c^2-s^2=2c^2-1$. Summing gives the first identity of \eqref{eq:fprime}. At
$\theta=0$, $c=1$ and $s=0$, so all terms but $c\sigma$ vanish and $f'(0)=\sigma$. By the adjoint identity
$\langle R,AV_{ij}\rangle=\langle A^{\top}R,V_{ij}\rangle$, $\sigma=\langle R,Q\rangle=\langle G,V_{ij}\rangle$,
which is $\theta_{ij}$ by \eqref{eq:res}.

\emph{Second derivative.} Differentiating the first identity once more, with $c'=-s$ and $s'=c$,
\[
\begin{aligned}
(-s\rho)'&=-c\rho,\\
(c\sigma)'&=-s\sigma,\\
[-\alpha s(c-1)]'&=-\alpha\big[c(c-1)+s^2\big]=-\alpha(1-c),\\
[\beta(2c^2-c-1)]'&=\beta s(1-4c),\\
(\gamma cs)'&=\gamma(c^2-s^2),
\end{aligned}
\]
which sums to the second identity of \eqref{eq:fprime}.

\emph{Second derivative at zero.} Evaluating the second identity at $c=1$, $s=0$,
\[
\begin{aligned}
(-s\rho)'|_{\theta=0}&=-c\rho=-\rho,\\
(c\sigma)'|_{\theta=0}&=-s\sigma=0,\\
[-\alpha s(c-1)]'|_{\theta=0}&=-\alpha\big[c(c-1)-s^2\big]=0,\\
[\beta(2c^2-c-1)]'|_{\theta=0}&=-\beta s(4c-1)=0,\\
(\gamma cs)'|_{\theta=0}&=\gamma(c^2-s^2)=\gamma.
\end{aligned}
\]
Hence $f''(0)=\gamma-\rho$. Here $\gamma=\norm{AV_{ij}}_F^2$, while
$\rho=\langle R,AMX\rangle=G_{i,:}X_{i,:}^{\top}+G_{j,:}X_{j,:}^{\top}$ (as expanded in the proof of
Proposition~\ref{prop:res}), so this agrees with \eqref{eq:curv}.
\end{proof}

\emph{Degree count.} The restricted objective \eqref{eq:ftrig} and its derivative \eqref{eq:fprime} are
quadratic in the variables $(c,s)$ --- degree at most two with respect to $c$ and $s$, not with respect
to $t$: the only quadratic products are $c^2$, $s^2$, and $cs$, together with the linear terms $c,s$ and
a constant; equivalently, their Fourier expansion in $\theta$ contains no harmonic of order higher than
two. Set $t=\tan(\theta/2)$ and $D=1+t^2$. The half-angle identities are
\[
c=\frac{1-t^2}{D},\qquad s=\frac{2t}{D},\qquad c-1=-\frac{2t^2}{D},\qquad
cs=\frac{2t(1-t^2)}{D^2}.
\]
Under this substitution each factor $c$ contributes numerator degree two and each factor $s$ numerator
degree one; a monomial of total degree $d$ in $(c,s)$ therefore has denominator $D^d$ and numerator degree
at most $2d$. Here $d=2$: a quadratic monomial carries denominator $D^2$, and a linear term carries $D$.
Since $D^2>0$, multiplying through by $D^2$ preserves the zeros; the resulting numerator has degree at most
four. Indeed $(1-t^2)^2$ from $c^2$ is degree four, $t(1-t^2)$ from $cs$ is degree three, and the
remaining terms have degree at most three. Hence the stationary equation in $t$ is a quartic rather than a
polynomial of higher degree. The half-angle substitution is what makes this possible: it rationally
parameterizes the circle and converts the trigonometric stationarity equation in $\theta$ into an algebraic
polynomial in $t$, whose roots can be obtained by closed-form quartic solves rather than a line search on
$\theta$. The only point not covered by a finite $t$ is $\theta=\pi$, treated separately below.

\begin{theorem}[Quartic closed form]\label{thm:quartic}
Let $t=\tan(\theta/2)$. Then $f'(\theta)=0$ iff
\begin{equation}
(2\beta-\sigma)\,t^4+(4\alpha-2\rho-2\gamma)\,t^3-6\beta\,t^2+(2\gamma-2\rho)\,t+\sigma=0 .
\label{eq:quartic}
\end{equation}
Hence the global minimizer of \eqref{eq:prob} over the circle \eqref{eq:circle} is obtained by evaluating
\eqref{eq:ftrig} at each real root (and at $\theta=\pi$ when it is stationary) and retaining the smallest value. No
step size, line search or tuning parameter is involved.
\end{theorem}
\begin{proof}
Using the half-angle identities above with $D=1+t^2$, the parameter $t=\tan(\theta/2)$ covers every
$\theta\in(-\pi,\pi)$. Since $D^2=(1+t^2)^2>0$, multiplying
$f'(\theta)$ by $D^2$ does not change its zeros: $f'(\theta)=0$ iff $D^2 f'(\theta)=0$.

Each of the five terms in \eqref{eq:fprime}, after multiplication by $D^2$, becomes a polynomial in $t$.
\begin{enumerate}[label=(\arabic*),leftmargin=1.6em]
\item $-s\rho$ becomes $-2\rho tD=-2\rho t(1+t^2)=-2\rho t-2\rho t^3$.
\item $c\sigma$ becomes $\sigma(1-t^2)D=\sigma(1-t^4)$.
\item $-\alpha s(c-1)$: since $s(c-1)=\frac{2t}{D}\big(-\frac{2t^2}{D}\big)=-\frac{4t^3}{D^2}$, it becomes
$4\alpha t^3$.
\item $\beta(2c^2-c-1)$: its numerator over $D^2$ is
\[
2(1-t^2)^2-(1-t^2)D-D^2=2t^4-6t^2,
\]
so it becomes $\beta(2t^4-6t^2)$.
\item $\gamma cs$ becomes $2\gamma t(1-t^2)=2\gamma t-2\gamma t^3$.
\end{enumerate}
Collecting like powers of $t$ gives
\[
\begin{aligned}
D^2 f'(\theta)={}&(2\beta-\sigma)t^4+(4\alpha-2\rho-2\gamma)t^3-6\beta\,t^2\\
&+(2\gamma-2\rho)t+\sigma,
\end{aligned}
\]
which is \eqref{eq:quartic}.

The half-angle parameter excludes $\theta=\pi$, where $t$ is infinite. There $c=-1$, $s=0$ and
$f'(\pi)=2\beta-\sigma$, which is exactly the leading coefficient of the quartic. Hence when
$\sigma=2\beta$ this coefficient vanishes, the quartic drops to a cubic, and $\theta=\pi$ is itself a
stationary point.

The coefficients of \eqref{eq:quartic} are real, so nonreal roots occur in conjugate pairs. Such a
root corresponds to no real angle: $t=\tan(\theta/2)$ is real for every $\theta\in(-\pi,\pi)$, and a
complex $t$ yields no real $\theta$. They are therefore discarded; only the real roots are mapped back
by $\theta=2\arctan t$.

The circle is compact, so the restricted objective attains its global minimizer on this circle; every minimizer is a
stationary point, with $\theta=\pi$ checked as above. Evaluating \eqref{eq:ftrig} at each real root and at
$\theta=\pi$, then retaining the smallest value, gives the global minimizer over \eqref{eq:circle}. The real
roots are obtained by Ferrari's formula or the eigen-decomposition of the $4\times4$ companion matrix, and are
polished to machine precision by a few Newton steps on \eqref{eq:fprime}.
\end{proof}

\begin{theorem}[Isotropic case: the Kogbetliantz angle]\label{thm:iso}
Assume $A^{\top}A=\mu I$. Then $\alpha=\gamma=\mu(\norm{X_{i,:}}^2+\norm{X_{j,:}}^2)$ and $\beta=0$, \eqref{eq:ftrig} reduces
to
\begin{equation}
f(\theta)=f(X)+(\alpha-\rho)(1-\cos\theta)+\sigma\sin\theta,
\label{eq:iso}
\end{equation}
and the exact minimizer is
\begin{equation}
\theta^{\star}=\operatorname{atan2}\big(-\sigma,\ \alpha-\rho\big).
\label{eq:atan2}
\end{equation}
Moreover $\tan\theta^{\star}=-\sigma/(\alpha-\rho)=-f'(0)/f''(0)$: the classical one-step Newton angle
$\theta^{N}=-f'(0)/f''(0)$ equals the tangent of the exact angle, and the difference between the two
rotation angles satisfies $\theta^{\star}-\theta^{N}=O(\theta^{\star\,3})$; the two resulting iterates
differ by the same order.
\end{theorem}
\begin{proof}
Write $P=AMX$, $Q=AV_{ij}$, so that $MX=e_iX_{i,:}+e_jX_{j,:}$; recalling
\eqref{eq:V}, $V_{ij}=e_jX_{i,:}-e_iX_{j,:}$.

\emph{The five constants under $A^{\top}A=\mu I$.} Since
\[
\langle P,Q\rangle=\langle MX,A^{\top}A V_{ij}\rangle=\mu\langle MX,V_{ij}\rangle,
\]
and the rows of $MX$ and $V_{ij}$ pair as
\[
\langle MX,V_{ij}\rangle=\langle X_{i,:},-X_{j,:}\rangle+\langle X_{j,:},X_{i,:}\rangle=0,
\]
we have $\beta=0$. Likewise,
\[
\alpha=\norm{P}_F^2=\mu\norm{MX}_F^2,\qquad
\gamma=\norm{Q}_F^2=\mu\norm{V_{ij}}_F^2,
\]
and the two rows in each outer product are orthogonal, so
\[
\norm{MX}_F^2=\norm{X_{i,:}}^2+\norm{X_{j,:}}^2,\qquad
\norm{V_{ij}}_F^2=\norm{X_{i,:}}^2+\norm{X_{j,:}}^2.
\]
Hence $\alpha=\gamma=\mu(\norm{X_{i,:}}^2+\norm{X_{j,:}}^2)$.

\emph{Reduction of the objective.} Substituting $\beta=0$ and $\alpha=\gamma$ into
\eqref{eq:ftrig}, the quadratic part in $(c,s)$ simplifies:
\[
\tfrac12\alpha\big[(c-1)^2+s^2\big]
=\tfrac12\alpha\big[c^2-2c+1+s^2\big]
=\alpha(1-c),
\]
while the linear terms give $(c-1)\rho+s\sigma=-\rho(1-c)+\sigma s$. Thus
\[
f(\theta)=f(X)+(\alpha-\rho)(1-\cos\theta)+\sigma\sin\theta,
\]
which is \eqref{eq:iso}.

\emph{Minimization.} Put $a=\alpha-\rho$, $b=\sigma$ and $q=\sqrt{a^2+b^2}$. Apart from the
constant $f(X)+a$, the increment is
\[
g(\theta)=-a\cos\theta+b\sin\theta=(-a,b)\cdot(\cos\theta,\sin\theta).
\]
As $(\cos\theta,\sin\theta)$ ranges over the unit circle, this inner product attains its minimum
$-q$ when $(\cos\theta,\sin\theta)$ is the unit vector opposite to $(-a,b)$, namely
\[
(\cos\theta^\star,\sin\theta^\star)=\frac{(a,-b)}{q}
=\frac{(\alpha-\rho,-\sigma)}{\sqrt{(\alpha-\rho)^2+\sigma^2}}.
\]
Therefore $\theta^\star=\operatorname{atan2}(-\sigma,\alpha-\rho)$, which is \eqref{eq:atan2}.
Differentiating $g$ twice, $g''(\theta)=a\cos\theta-b\sin\theta$, and at the minimizer
\[
g''(\theta^\star)=\frac{a^2+b^2}{q}=q>0,
\]
so the minimizer is strict when $q>0$; if $q=0$ then $\sigma=0$ and $\alpha=\rho$, and $g\equiv0$.

\emph{Comparison with the Newton angle.} Dividing the two coordinates gives
\[
\tan\theta^\star=\frac{\sin\theta^\star}{\cos\theta^\star}
=-\frac{\sigma}{\alpha-\rho}.
\]
By \eqref{eq:fprime}, $f'(0)=\sigma$ and, since $\gamma=\alpha$,
$f''(0)=\gamma-\rho=\alpha-\rho$. Hence the one-dimensional Newton angle
$\theta^{N}=-f'(0)/f''(0)$ satisfies
\[
\theta^{N}=-\frac{\sigma}{\alpha-\rho}=\tan\theta^\star.
\]
Since $\tan\theta^\star=\theta^\star+O(\theta^{\star\,3})$, the two differ by
$\theta^\star-\theta^{N}=O(\theta^{\star\,3})$.
\end{proof}
\begin{remark}[The two-argument arctangent]\label{rem:atan2}
$\operatorname{atan2}(y,x)$ is the two-argument arctangent: the unique $\theta\in(-\pi,\pi]$ with
$\sin\theta=y/\sqrt{x^2+y^2}$ and $\cos\theta=x/\sqrt{x^2+y^2}$. Its first argument is the numerator of the
\emph{sine} and its second that of the \emph{cosine}, the order used by \texttt{atan2(y,x)} in \textsf{MATLAB},
so \eqref{eq:atan2} reads $y=-\sigma$, $x=\alpha-\rho$. One argument would not do:
$\arctan$ returns values in $(-\pi/2,\pi/2)$ only, whereas the minimizer of \eqref{eq:iso} is
$\theta^\star=-\varphi$ with $\varphi=\operatorname{atan2}(\sigma,\alpha-\rho)$, since \eqref{eq:iso} is
$f(X)+(\alpha-\rho)-q\cos(\theta+\varphi)$ with $q=\sqrt{\sigma^2+(\alpha-\rho)^2}$; the branch is fixed by
$\cos\theta^\star=(\alpha-\rho)/q$. When $\alpha-\rho<0$ the pair is concave at $\theta=0$, $f''(0)<0$, and the
minimizer lies $\pi$ away: $\operatorname{atan2}$ returns that point, whereas the curvature angle
$\theta^{N}=-\sigma/(\alpha-\rho)$, being only $\tan\theta^\star$, sends the iteration uphill. This is the concrete
sense in which \eqref{eq:atan2} carries a guarantee that the Newton angle does not.
\end{remark}

\begin{remark}[Classical special case]\label{rem:kog}
For $A=I$, $B=Y$ (orthogonal Procrustes / polar decomposition) \eqref{eq:atan2} becomes
$\theta^{\star}=\operatorname{atan2}(K_{ij}-K_{ji},K_{ii}+K_{jj})$ with $K=XY^{\top}$, the Kogbetliantz angle
\cite{kogbetliantz1955,hestenes1958}; a full cyclic sweep of these angles converges to the polar factor. The general
quartic \eqref{eq:quartic} is thus a strict generalization of the classical closed-form rotation.
\end{remark}

\subsection{Algorithm}\label{sec:alg}
Because $G=A^{\top}R$ and both $R$ and $G$ change by rank-two terms when rows $i,j$ are rotated,
\begin{equation}
R\leftarrow R+A_{:,i}\,\Delta X_{i,:}+A_{:,j}\,\Delta X_{j,:},\qquad
G\leftarrow G+(A^{\top}A)_{:,i}\,\Delta X_{i,:}+(A^{\top}A)_{:,j}\,\Delta X_{j,:},
\label{eq:rank2}
\end{equation}
the pair can be processed at cost $\Theta(mp)$ \emph{without any global gradient}. Let
$a_{ij}=(A^{\top}A)_{ij}$, $n_{ij}=X_{i,:}X_{j,:}^{\top}$, $n_{ii}=\norm{X_{i,:}}^2$, $n_{jj}=\norm{X_{j,:}}^2$. The five constants
\eqref{eq:const} then read
\begin{align}
\alpha&=a_{ii}n_{ii}+2a_{ij}n_{ij}+a_{jj}n_{jj}, &
\gamma&=a_{jj}n_{ii}-2a_{ij}n_{ij}+a_{ii}n_{jj},\notag\\
\beta&=a_{ij}(n_{ii}-n_{jj})+(a_{jj}-a_{ii})n_{ij}, &
\rho&=X_{i,:}G_{i,:}^{\top}+X_{j,:}G_{j,:}^{\top},\qquad \sigma=X_{i,:}G_{j,:}^{\top}-X_{j,:}G_{i,:}^{\top},
\label{eq:O1}
\end{align}
so apart from the rank-two update \eqref{eq:rank2}, the per-pair work is $O(1)$: $\rho,\sigma$ read two rows of $G$, and
the Gram entries are cached. Two schedules are natural: cyclic (Algorithm~\ref{alg:cyc}) and pivoted by $|\theta_{ij}|$
(Algorithm~\ref{alg:piv}); \S\ref{sec:cost} explains why the cyclic order is the one we analyze.

\begin{algobox}{Cyclic quartic-exact Givens descent}{alg:cyc}
\textbf{Input:} $A,B$, $X_0\in\St(n,p)$, pairs per epoch $K$ (default $n$).\\
$R\leftarrow AX_0-B$;\quad $G\leftarrow A^{\top}R$;\quad cache $a_{ii}=(A^{\top}A)_{ii}$\\[2pt]
\textbf{repeat} for epochs $k=1,2,\dots$\par\vspace{2pt}
\begin{tabular}{@{}p{8.9cm}@{\hspace{2mm}}r@{}}
\textbf{for} the $K$ scheduled pairs $(i,j)$ (cyclic order, randomized start) \textbf{do} &\\
\quad build $\alpha,\beta,\gamma,\rho,\sigma$ from \eqref{eq:O1} & $O(1)$ \\
\quad \textbf{if} $A^{\top}A=\mu I$: $\theta\leftarrow\operatorname{atan2}(-\sigma,\alpha-\rho)$ & \eqref{eq:atan2} \\
\quad \textbf{else}: real roots $t$ of \eqref{eq:quartic}; select the root minimizing
\eqref{eq:ftrig}, set $\theta\leftarrow2\arctan t$, then refine with a few Newton steps
$\theta\leftarrow\theta-f'(\theta)/f''(\theta)$ on \eqref{eq:fprime} & \\
\quad \textbf{if} $f$ would increase: $\theta\leftarrow0$ & monotone \\
\quad apply $H_{ij}(\theta)$ to rows $i,j$; update $R,G$ by \eqref{eq:rank2} & $\Theta(mp)$ \\
\textbf{end for} & \\
\quad (optional stopping test: one gradient) & $\Theta(nmp)$ \\
\end{tabular}\\
\textbf{until} budget exhausted
\end{algobox}

\begin{algobox}{Pivoted variant (largest residual first)}{alg:piv}
Same as Algorithm~\ref{alg:cyc}, except that at the start of each epoch one matrix $GX^{\top}$ is formed
($\Theta(n^2p)$), the pairs with the $K$ largest $|\theta_{ij}|=|(GX^{\top})_{ji}-(GX^{\top})_{ij}|$ are selected, and
those pairs are processed from the freshest available $R,G$. Only the ordering is stale by at most one epoch; the angles
are not.
\end{algobox}

\begin{theorem}[Monotonicity and stationarity of limit points]\label{thm:conv}
Let $\{X_k\}$ be generated by Algorithm~\ref{alg:cyc} (any sweeping order that visits every pair infinitely often), where
each pair is moved to the global minimizer of \eqref{eq:ftrig} over the circle; if the computed minimizer would increase
$f$, the step is rejected. Then $f(X_k)$ is nonincreasing and every limit point of $\{X_k\}$ is stationary.
\end{theorem}
\begin{proof}
Monotonicity is by construction. Let $X_\star$ be a limit point. For a pair $(i,j)$ let
$m_{ij}(X)=\min_\theta f(H_{ij}(\theta)X)$, which is continuous on $\St$ because $\St$ is compact and $(\theta,X)\mapsto
f(H_{ij}(\theta)X)$ is continuous. Each pair is visited infinitely often; along the subsequence where pair $(i,j)$ is
processed, the iterate converges to $X_\star$ and $f(X_{k+1})\le m_{ij}(X_k)$. Since $f(X_k)$ converges, passing to the
limit gives $f(X_\star)=m_{ij}(X_\star)$ for every pair. Thus $\theta=0$ attains the circle minimum, so its first
derivative vanishes and $\theta_{ij}(X_\star)=0$; Proposition~\ref{prop:stat} finishes the proof.
\end{proof}

\section{Cost of a pair, and of a sweep}
\label{sec:cost}

A Givens rotation is local in two senses, and not in a third. It is local in the \emph{update}: rotating rows $i,j$
replaces them by a $2\times2$ combination of themselves, at $O(p)$ flops. It is local in the \emph{columns of $A$}: since
$R=AX-B$ changes by $A_{:,i}\Delta X_{i,:}+A_{:,j}\Delta X_{j,:}$, the residual is refreshed from two columns of
$A$ at $O(mp)$ flops; the gradient is refreshed analogously from two columns of $C=A^{\top}A$, at $O(np)$ flops. It is
\emph{not} local in the equations: every one of the $m$ rows of $R$ changes, because the columns of $A$ are dense.
Consequently
\begin{equation}
\text{cost of one pair}=\underbrace{4mp}_{\text{residual refresh}}+\underbrace{4np}_{\text{gradient refresh}}+O(p),
\qquad \text{one gradient}=2mnp\ \text{flops},
\label{eq:paircost}
\end{equation}
and this one line contains the whole economics of the coordinate system: a pair is cheap measured against a gradient,
while a sweep is not, because a sweep contains $n(n-1)/2$ of them. The per-pair locality buys the $1/n$ factor;
the quadratic count of pairs takes it back over a sweep.

\paragraph{Flop count.} Count one multiplication or one addition as one flop. A rank-one update
$Y\leftarrow Y+ad^{\top}$, with $a\in\R^{r\times1}$ and $d\in\R^{p\times1}$, touches $rp$ entries at $2rp$ flops.
One gradient $G=A^{\top}R$ has $np$ entries, each a length-$m$ dot product, hence $2mnp$ flops. For one pair,
rotating the two rows and forming $\rho,\sigma$ by four length-$p$ dot products costs $O(p)$; the residual refresh
and the gradient refresh are each two rank-one updates, contributing $2\cdot2mp=4mp$ and $2\cdot2np=4np$,
respectively. Thus one pair costs $4mp+4np+O(p)$. Measured in units of one gradient,
\[
\frac{4mp+4np+O(p)}{2mnp}
=\frac{2}{n}+\frac{2}{m}+O\!\left(\frac{1}{mn}\right)
=O\!\left(\frac{1}{n}\right),
\]
where the last equality uses $m\ge n$. A sweep visits $N=n(n-1)/2$ pairs, so it costs
\[
N\left(\frac{2}{n}+\frac{2}{m}\right)
=(n-1)+\frac{n(n-1)}{m}=O(n)
\]
gradient-equivalents. The selection test forms $GX^{\top}$, an $n\times p$ times $p\times n$ product at $2n^{2}p$
flops, hence $2n^{2}p/(2mnp)=n/m$ gradient-equivalents.

\begin{proposition}[Sweep accounting]\label{prop:cover}
Let $m,n,p$ be as above and count everything in units of $2mnp$ flops.
\begin{enumerate}[label=(\alph*),leftmargin=1.6em]
\item One pair costs $O(1/n)$ of a gradient; a complete sweep of the $n(n-1)/2$ pairs costs $O(n)$
gradient-equivalents.
\item Coverage is not a matter of ordering: a schedule that processes $K$ pairs per epoch needs $n(n-1)/(2K)$ epochs to
visit every coordinate once, so a full cover costs $n(n-1)/2$ pair visits whatever the schedule. Reordering
redistributes the work in time; it cannot remove it.
\item A \emph{test} is never cheap: obtaining all $\theta_{ij}$ from one matrix $GX^{\top}$ costs $\Theta(n^{2}p)$, i.e.\
$n/m$ gradient-equivalents. Locality applies to the steps, not to the information that selects them.
\end{enumerate}
\end{proposition}
\begin{proof}
(a) follows from \eqref{eq:paircost} summed over $N=n(n-1)/2$ pairs:
$N(2/n+2/m)=(n-1)+n(n-1)/m=O(n)$; (b) and (c) are arithmetic.
\end{proof}

The per-pair work \eqref{eq:paircost} does not grow with $n$, but the number of pairs grows quadratically, so a sweep
becomes more expensive as the coordinate system grows while every step stays at $\Theta(mp)$; the $m$-dependence
cancels in the gradient ratio, so the per-pair order is unchanged by the choice of $m$.

\paragraph{The one genuine reduction: $(A^{\top}A,A^{\top}B)$.} For a quadratic objective the data enter only through
$C=A^{\top}A\in\R^{n\times n}$ and $c=A^{\top}B\in\R^{n\times p}$:
\begin{equation}
f(X)=\tfrac12\tr(X^{\top}CX)-\tr(X^{\top}c)+\tfrac12\norm{B}_F^2,\qquad G=CX-c .
\label{eq:reduced}
\end{equation}
Computed once at $\Theta(mn^{2}+mnp)$, they remove $m$ from every subsequent operation: the five constants
\eqref{eq:const}, the quartic \eqref{eq:quartic} and the step are all readable from $(C,c,X)$, of size $n^{2}+np$, at
$O(1)$ or $\Theta(np)$ per pair. This is a property of the \emph{quadratic objective}, not of the Givens coordinate; a
pair of the sweep still needs neither a full gradient nor a fresh residual, only $A_{:,i},A_{:,j}$ and the two rows of
$G$ that it touches --- the $\Theta(mp)$ of \eqref{eq:paircost}, not less.

\begin{remark}[Why the visiting order does not concentrate the work]\label{rem:select}
Pivoting on the largest residual is the natural hope: always take the coordinate that is most violated. Here it cannot
help, because $S=\skw(GX^{\top})$ is dense --- even far from stationarity its entries are of comparable size --- so
ordering the pairs by $|\theta_{ij}|$ permutes the order of the visits rather than concentrating the work, while the test
that produces the order costs $\Theta(n^{2}p)$ per epoch, $n/m$ gradient-equivalents by
Proposition~\ref{prop:cover}(c). We therefore analyze the cyclic order and state Algorithm~\ref{alg:piv} only for
completeness.
\end{remark}

\paragraph{Memory.} The iteration carries $R\in\R^{m\times p}$ and $G\in\R^{n\times p}$; with the reduction
\eqref{eq:reduced} one additionally stores $C\in\R^{n\times n}$ and $c\in\R^{n\times p}$, i.e.\ $\Theta(mp+n^{2}+np)$. No
$n\times n$ factorization of $A$ is formed, and no Hessian of $f$ is assembled.

\section{Numerical experiments}\label{sec:exp}

\subsection{Setup}\label{sec:setup}
Only Algorithm~\ref{alg:cyc} is run in this section. Every number reported is a property of this iteration --- how fast
the pair residual is removed, how exactly the constraint is preserved, and how the conditioning of $A$ enters the rate
--- and no comparison with another method is made or implied. What is checked is that the objects of
\S\ref{sec:givens}--\S\ref{sec:alg} are the objects the algorithm actually computes; what is measured is the behavior
that Theorem~\ref{thm:conv} leaves open, namely the speed.

All runs use $m=400$, $n=100$, $p=4$ and
\begin{equation}
A=Q_1\,\mathrm{diag}\big(\mathrm{logspace}(0,-\log_{10}\kappa,n)\big)\,Z,\qquad B=AX_\star,\qquad \kappa\in\{1,10,30,100,300\},
\label{eq:inst}
\end{equation}
with $Q_1,Z$ orthogonal, $X_\star\in\St(n,p)$; the right-hand side is consistent, so a zero-residual minimizer exists and
$f_\star=0$. $X_0$ is a random point of $\St(n,p)$ (orthonormalised Gaussian), the seed is fixed, and each run performs
$150$ sweeps of the $n(n-1)/2=4950$ pairs in cyclic order, with the quartic root of Theorem~\ref{thm:quartic} and the
monotone guard of Algorithm~\ref{alg:cyc}. The quartic is solved through the eigenvalues of its $4\times4$
companion matrix (MATLAB \texttt{roots}); no Ferrari radicals are formed, and a few Newton steps on
\eqref{eq:fprime} polish the retained real root. Implementation: the MATLAB script \texttt{matlab/exp\_convergence.m}.

Because $f_\star=0$ the objective gap is $f(X_k)$ itself. The stationarity measure is
$\norm{S_k}_F=\norm{\skw(G_kX_k^{\top})}_F$ and the feasibility measure is $\norm{X_k^{\top}X_k-I_p}_F$. Cost is
accounted by \eqref{eq:paircost}: one sweep is $O(n)$ gradient-equivalents at $n=100$, and every
cyclic run below applies $150\times4950=7.43\times10^{5}$ rotations.

\subsection{Verification of the identities}
\begin{table}[t]
\centering
\caption{Verification of the statements used above (floating point, 1 unit $\approx$ machine precision).}
\label{tab:verify}
\footnotesize
\begin{tabular}{lll}
\toprule
checked quantity & setting & measured \\
\midrule
$\theta_{ij}+2[\skw(GX^{\top})]_{ij}$ & 190 pairs, $n=20$ & $2.8\times10^{-17}$ \\
expansion \eqref{eq:ftrig} vs direct evaluation & 300 pairs, random $\theta$ & $3.5\times10^{-16}$ \\
quartic root vs 1-D brute-force minimum & 400 pairs, general $A$ & excess $4.4\times10^{-16}$ \\
$\operatorname{atan2}$ vs quartic, $A^{\top}A=\mu I$ & 66 pairs & $9.8\times10^{-14}$ (angle) \\
$\tan\theta^\star$ vs $-f'(0)/f''(0)$, $A^{\top}A=\mu I$ & 200 pairs & $4.4\times10^{-16}$ (relative) \\
\bottomrule
\end{tabular}
\end{table}
Table~\ref{tab:verify} confirms that \eqref{eq:res} reproduces $S=\skw(GX^{\top})$ to one rounding unit, that the
$O(1)$ expansion \eqref{eq:ftrig} is the objective and not a model of it,
and that the quartic root is a global minimizer of the subproblem to machine precision. In the isotropic test the two
closed forms agree to $9.8\times10^{-14}$ in angle, and $\tan\theta^\star$ matches $-f'(0)/f''(0)$ to $4.4\times10^{-16}$ relative
accuracy, so the classical Newton angle is the tangent of the exact one as Theorem~\ref{thm:iso} asserts. The
first-order data of \eqref{eq:res} also agree with the Riemannian directional derivative along $V_{ij}$ to
$5.6\times10^{-17}$, which is the content of Remark~\ref{rem:geo}: the same number, read as a Euclidean and as a
Riemannian derivative.

\subsection{Convergence of the sweep}\label{sec:conv}
\begin{table}[t]
\centering
\caption{Objective gap $f(X_k)$ at selected sweeps ($f_\star=0$) and the measured factor $\rho$ of the sweep,
$f(X_k)-f_\star\propto\rho^{k}$, fitted on the window in which the gap lies in $[10^{-12},10^{-4}]$. One instance family
\eqref{eq:inst}, $n=100$, $p=4$, one seed, $150$ sweeps. At $\kappa=1$ the gap reaches the machine floor within a few
sweeps, a tail too short to fit, so that row is left out.}
\label{tab:conv}
\footnotesize
\setlength{\tabcolsep}{5pt}
\begin{tabular}{lccccc}
\toprule
$\kappa$ & $k=1$ & $k=20$ & $k=60$ & $k=150$ & $\rho$ \\
\midrule
$1$   & $1.16\times10^{-5}$ & $4.45\times10^{-15}$ & $4.45\times10^{-15}$ & $4.45\times10^{-15}$ & -- \\
$10$  & $4.51\times10^{-3}$ & $6.77\times10^{-13}$ & $5.78\times10^{-14}$ & $5.78\times10^{-14}$ & $0.32$ \\
$30$  & $4.68\times10^{-3}$ & $1.18\times10^{-5}$ & $3.72\times10^{-9}$ & $4.25\times10^{-13}$ & $0.83$ \\
$100$ & $2.45\times10^{-3}$ & $1.23\times10^{-4}$ & $2.37\times10^{-5}$ & $1.13\times10^{-6}$ & $0.97$ \\
$300$ & $1.66\times10^{-3}$ & $6.42\times10^{-5}$ & $2.06\times10^{-5}$ & $7.61\times10^{-6}$ & $0.98$ \\
\bottomrule
\end{tabular}
\end{table}

\begin{figure}[t]
\centering
\includegraphics[width=0.86\textwidth]{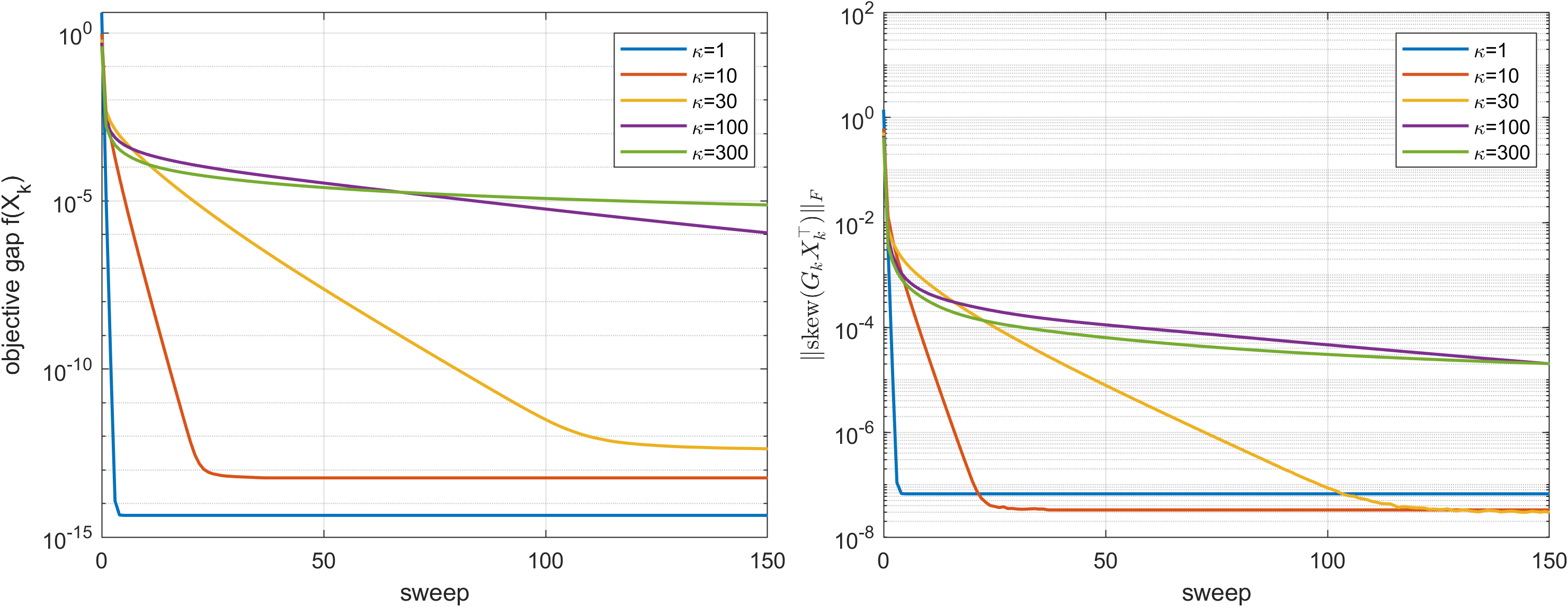}
\caption{Cyclic quartic-exact sweep at five condition numbers of \eqref{eq:inst}. Left: gap $f(X_k)-f_\star$. Right:
residual $\norm{\skw(G_kX_k^{\top})}_F$. Both axes logarithmic; no auxiliary algorithm is present, so no markers.}
\label{fig:conv}
\end{figure}

Table~\ref{tab:conv} and Fig.~\ref{fig:conv} report the three quantities that the theory separates. First, the step does
what Theorem~\ref{thm:quartic} says: the guard never fires, $f(X_k)$ decreases at every rotation, and the subproblem is
minimized rather than shortened. Second, the constraint is preserved without help: with no retraction and no
re-orthogonalization, the feasibility error stays below $9\times10^{-15}$ and does not grow with $k$; the drift is a
rounding walk on an orthogonal matrix, not an accumulation. Third, the rate.

At $\kappa=1$ and $\kappa=10$ the gap reaches the machine floor, $4.45\times10^{-15}$ and
$5.78\times10^{-14}$, and the stationarity measure is at the $10^{-8}$--$10^{-7}$ level of the rounding error of $f$.
At $\kappa=30$ the gap reaches $4.25\times10^{-13}$. At $\kappa=100$ and $\kappa=300$ the sweep stalls: the fitted
factors are $0.97$ and $0.98$, and after $150$ sweeps the gaps are $1.13\times10^{-6}$ and
$7.61\times10^{-6}$, with $\norm{S_k}_F=2.02\times10^{-5}$ and $2.04\times10^{-5}$.

The factor is a property of $A^{\top}A$, not of the coordinate: only the coupling changes from row to row. Linearizing
one sweep at $X_\star$ gives the same picture: each rotation acts on two rows and is orthogonal, so the sweep preserves
$X^{\top}X$, and the nonunit eigenvalues of its Jacobian control the per-sweep contraction. When their modulus is close
to one, a sweep buys only a small fraction of a decade; this is a diagnostic, not a theorem. Conditioning is a proxy for
that spectrum: in \eqref{eq:inst} the coupling grows with $\kappa$, and the fitted factor rises from $0.32$ at
$\kappa=10$ to $0.98$ at $\kappa=300$. For $\kappa\le10$ the factors measure a transient; from $\kappa=30$ they are
tails.

The measured rate is geometric, not superlinear. A sweep is a Gauss--Seidel pass over the $\Theta(n^{2})$ coupled
$2\times2$ blocks of $S$: each pair annihilates its own block exactly and modifies the blocks that share a row with it, so
the progress of a sweep is set by the spectral radius of the sweep operator, i.e.\ by how strongly the coordinates are
coupled through $A^{\top}A$ --- in \eqref{eq:inst} by $\kappa$. Exactness makes each step optimal in its own coordinate
and makes the iteration monotone; it does not accelerate the outer iteration. Exactness governs each iterate, the
spectrum of $A^{\top}A$ governs the rate, and neither substitutes for the other.

\subsection{Rate at other sizes}\label{sec:sizes}
\begin{figure}[t]
\centering
\includegraphics[width=\textwidth]{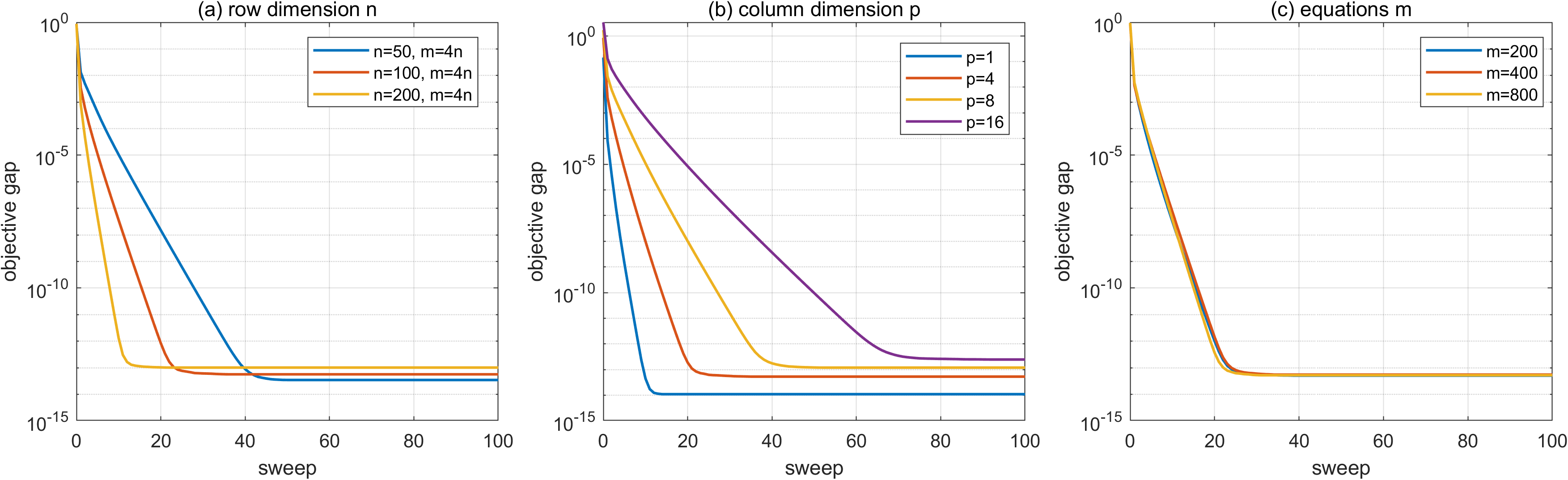}
\caption{The sweep at fixed $\kappa=10$ and other sizes. Objective gap $f(X_k)-f_\star$ against the sweep index for
(a) $n=50,100,200$ with $m=4n$; (b) $p=1,4,8,16$; (c) $m=200,400,800$. Logarithmic ordinate, $100$ sweeps.}
\label{fig:sizes}
\end{figure}

Table~\ref{tab:conv} varies $\kappa$ at a fixed size. Fig.~\ref{fig:sizes} varies the size at fixed $\kappa=10$, in
three directions: $n=50,100,200$ with $m=4n$; $p=1,4,8,16$ with $m=400$, $n=100$; $m=200,400,800$ with $n=100$, $p=4$.
The $n$ and $m$ runs all reach the machine floor (final gaps $3.5\times10^{-14}$, $5.7\times10^{-14}$,
$1.0\times10^{-13}$ and $5.1\times10^{-14}$, $5.5\times10^{-14}$, $5.3\times10^{-14}$); the $p$ runs degrade
systematically, from $1.1\times10^{-14}$ at $p=1$ to $2.5\times10^{-13}$ at $p=16$.

Two of these are exact rather than empirical. Since $A=U\operatorname{diag}(s)V^{\top}$ with $U$ orthonormal columns,
$A^{\top}A=V\operatorname{diag}(s^{2})V^{\top}$ does not change with $m$ at all: the Gram matrix is the same, and the
small spread across the three $m$ is rounding in the path. And the rate does not see $n$ because the rotation basis does
not enter the linearization beyond the spectrum of the same Gram matrix. What is left is $p$, which enters through the
dimension of the tangent space: with more columns, more blocks are coupled at every rotation.

Size then changes the price of a sweep, not its rate: $n$ and $m$ enter the flop count of \S\ref{sec:cost} and the
$\Theta(n^{2})$ number of pairs, while the contraction stays geometric. Feasibility is below
$2.1\times10^{-14}$ in all ten runs.

\subsection{Pivoted selection}\label{sec:pivot}
\begin{figure}[t]
\centering
\includegraphics[width=\textwidth]{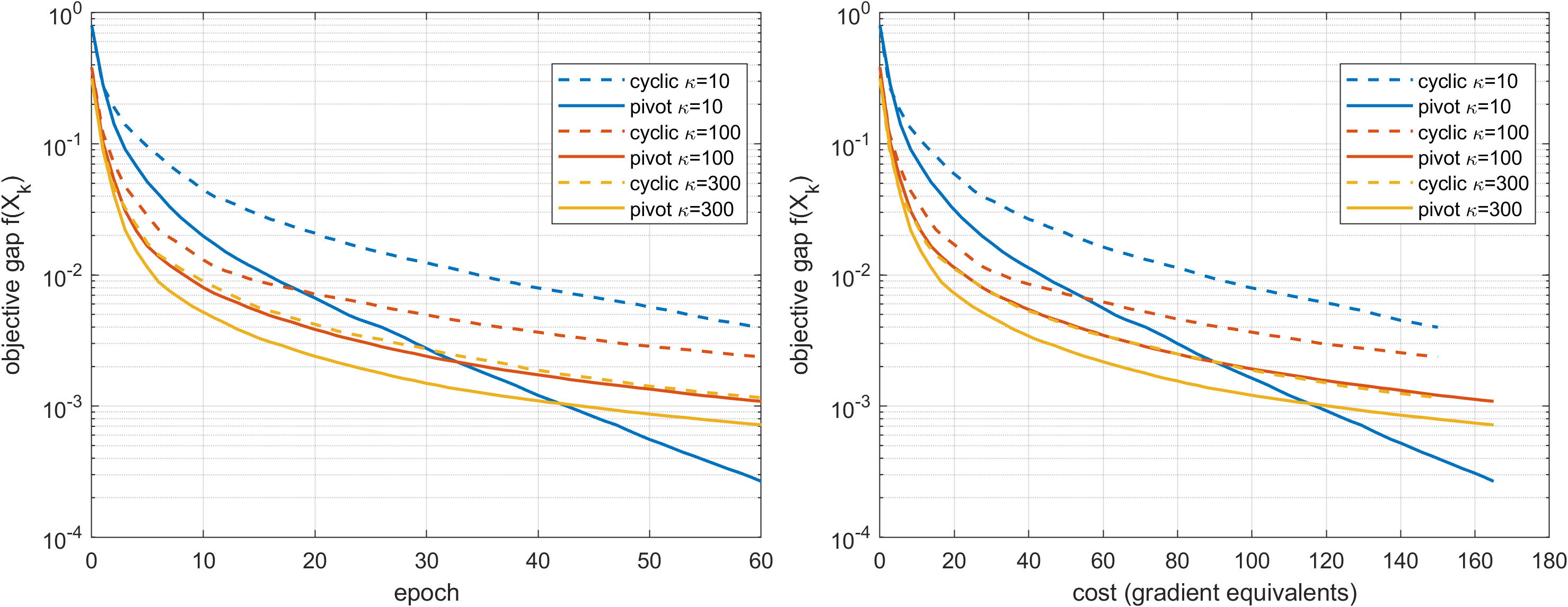}
\caption{Cyclic versus pivoted Givens descent at $\kappa=10,100,300$, $K=n$ pairs per epoch.
Left: objective gap against epoch. Right: objective gap against cost in gradient equivalents.
Dashed: cyclic; solid: pivoted. Logarithmic ordinate.}
\label{fig:pivot}
\end{figure}

The cyclic sweep visits every pair in a fixed order. Algorithm~\ref{alg:piv} instead forms $GX^{\top}$ at the start
of each epoch and processes the $K=n$ pairs with largest $|\theta_{ij}|=|(GX^{\top})_{ji}-(GX^{\top})_{ij}$.
Fig.~\ref{fig:pivot} compares the two schedules at $\kappa=10,100,300$, with $K=n$ pairs per epoch and $60$ epochs.
The pivoted schedule reaches a smaller gap at every epoch: after $60$ epochs the cyclic gaps are
$3.99\times10^{-3}$, $2.37\times10^{-3}$, $1.16\times10^{-3}$, while the pivoted gaps are
$2.67\times10^{-4}$, $1.09\times10^{-3}$, $7.18\times10^{-4}$, a reduction by $15.0\times$, $2.18\times$, and
$1.61\times$. The gain is largest at mild conditioning and shrinks as the problem hardens. The right panel plots the
gap against cost in gradient equivalents: the pivoted rule pays the $\Theta(n^{2}p)$ selection test of
Proposition~\ref{prop:cover}(c) every epoch, so its advantage per unit cost is smaller than its advantage per epoch,
though it still lies below the cyclic curve. This is consistent with Remark~\ref{rem:select}: $S$ is dense, so
pivoting permutes the order of the visits rather than concentrating the work.

\subsection{Where the closed form ends}\label{sec:domain}
The quartic \eqref{eq:quartic} exists because the objective is quadratic in $AX-B$. For a robust loss
$f(X)=\sum_{l,k}\log\big(1+(R_{lk}/\sigma)^{2}\big)$ the same construction gives
\[
f''_{ij}(0)=\langle\varphi''\odot AV_{ij},AV_{ij}\rangle-\big(G_{i,:}X_{i,:}^{\top}+G_{j,:}X_{j,:}^{\top}\big),\qquad
\varphi''(r)=\frac{2(\sigma^{2}-r^{2})}{(\sigma^{2}+r^{2})^{2}},
\]
which is \emph{negative} whenever the residuals of the pair exceed $\sigma$: the circle can be concave at $\theta=0$,
there is no quartic, and the coordinate has to be searched along the circle. Monotonicity survives a backtracking rule,
but what the closed form was introduced for --- no step size, no line search, no tuning --- is lost. The quartic is a
property of the least-squares structure, not of the Givens coordinate; we do not pursue the non-quadratic case.

\subsection{Scope of the evidence}\label{sec:scope}
The evidence is one instance family \eqref{eq:inst} ($n=100$, $p=4$, one seed), five condition numbers
$\kappa\in\{1,10,30,100,300\}$, the cyclic--pivoted comparison at $\kappa=10,100,300$, and the size scans of
\S\ref{sec:sizes}; nothing is claimed beyond this family. The cost statements of \S\ref{sec:cost} are accounting,
not timings. What the section does establish is the mechanism: exact step, monotone and exactly feasible iterates,
geometric rate set by the spectrum of $A^{\top}A$.

\section{Discussion}
What the paper delivers is a piece of geometry and a guarantee. A Givens rotation is a coordinate of $\St(n,p)$ whose
residual is an entry of $\skw(GX^{\top})$, whose restricted objective is a degree-two trigonometric polynomial with a
closed-form quartic minimizer that degenerates to Kogbetliantz's angle when $A^{\top}A$ is isotropic, and whose iterates
stay exactly on the manifold with no retraction and no re-orthogonalization. Three facts about the resulting iteration
are independent of problem size: it is monotone, every limit point is stationary, and every iterate is feasible to machine
precision. None of these is an asymptotic statement, and none requires a step size.

The price is equally structural, and it is where the honest limitations live.

\begin{enumerate}[label=(\arabic*),leftmargin=1.8em]
\item \emph{A pair removes one block, not the residual.} An exact minimization of the coordinate $(i,j)$ removes one
$2\times2$ block of the KKT residual $S$ and leaves the other $\Theta(n^{2})$ blocks untouched; worse, it perturbs the
blocks that share a row with it. A sweep is therefore a Gauss--Seidel pass whose rate is the spectral radius of the sweep
operator, read off the linearization of a sweep at the solution (\S\ref{sec:conv}): its spectral radius is fixed by the
spectrum of $A^{\top}A$, and the fitted sweep factor rises with $\kappa$, from $0.32$ at $\kappa=10$ to $0.98$ at
$\kappa=300$. So it is the spectrum, not the condition number alone, that governs the rate; small
$1-\rho$ is what leaves a run short of decades. Exactness buys the correctness of the step and the monotonicity of the
sequence; it cannot buy a rate, because the information that a rate would need is spread over all $n(n-1)/2$ coordinates
at once.
\item \emph{Locality sits in the update, not in the equations.} A pair costs $\Theta(mp)$ because the columns of $A$ are
dense: refreshing $R$ touches two columns of $A$ but changes all $m$ equations, so a sweep costs $\Theta(n)$
gradient-equivalents (Proposition~\ref{prop:cover}) while a step costs $O(1/n)$ of one. Selection cannot repair this: the
residual is dense (Remark~\ref{rem:select}) and the test that would select costs $\Theta(n^{2}p)$.
\end{enumerate}

Where is it the right tool? Wherever the \emph{product} is the guarantee rather than the rate: a factor wanted to
machine precision, a long run whose constraint must not drift, a monotone sweep predictable because no step size can
overshoot, a polishing pass over an iterate produced elsewhere. One untested route could change the arithmetic:
incremental, with $(C,c)$ updated by rank-one terms and $X$ warm, where a pair would cost $O(p)$ instead of
$\Theta(mp)$.

\section{Conclusion}
We have constructed an exact coordinate method for Stiefel-constrained least squares and accounted for what it costs.
The pair residual $\theta_{ij}=2[\skw(GX^{\top})]_{ji}$ characterises stationarity, the rotations span the tangent
space, and the restricted objective is a degree-two trigonometric polynomial whose exact minimizer is a root of an
explicit quartic --- the Kogbetliantz angle when $A^{\top}A=\mu I$, with the Newton angle as its tangent. The iteration
is monotone with stationary limit points, and every iterate is exactly feasible with no retraction and no
re-orthogonalization. The accounting is explicit at the order level: a pair is $O(1/n)$ of a gradient, a sweep
$O(n)$ gradients, a test $O(n/m)$ gradients, and the rate is geometric, set by the spectrum of $A^{\top}A$. What the exact step
buys is a proof and a feasible iterate at every step, worth having where the product is the guarantee; a rate is what it
does not buy.


\begin{thebibliography}{99}
\scriptsize\setlength{\itemsep}{0.5pt plus 0.2pt}\setlength{\parsep}{0pt}
\bibitem{kaczmarz1937} S.~Kaczmarz, Angen\"aherte Aufl\"osung von Systemen linearer Gleichungen, \emph{Bull. Acad. Polon.
Sci. Lett. A} 35 (1937) 355--357.
\bibitem{wen2013} Z.~Wen, W.~Yin, A feasible method for optimization with orthogonality constraints,
\emph{Math. Program.} 142 (2013) 397--434.
\bibitem{absil2008} P.-A.~Absil, R.~Mahony, R.~Sepulchre, \emph{Optimization Algorithms on Matrix Manifolds},
Princeton University Press, 2008.
\bibitem{edelman1998} A.~Edelman, T.~A.~Arias, S.~T.~Smith, The geometry of algorithms with orthogonality constraints,
\emph{SIAM J. Matrix Anal. Appl.} 20 (1998) 303--353.
\bibitem{kogbetliantz1955} E.~Kogbetliantz, Solution of linear equations by diagonalization of coefficients matrix,
\emph{Quart. Appl. Math.} 13 (1955) 123--132.
\bibitem{hestenes1958} M.~R.~Hestenes, Inversion of matrices by biorthogonalization and related results,
\emph{J. Soc. Indust. Appl. Math.} 6 (1958) 51--90.
\bibitem{golubvanloan} G.~H.~Golub, C.~F.~Van Loan, \emph{Matrix Computations}, 4th ed., Johns Hopkins University Press, 2013.
\bibitem{han2024} A.~Han, P.~Jawanpuria, B.~Mishra, Riemannian coordinate descent algorithms on matrix manifolds,
\emph{Proc. ICML} (PMLR 235), 2024, pp.~17393--17415.
\bibitem{hu2018} J.~Hu, A.~Milzarek, Z.~Wen, Y.~Yuan, Adaptive quadratically regularized Newton method for Riemannian
optimization, \emph{SIAM J. Matrix Anal. Appl.} 39 (2018) 1181--1207.
\bibitem{huang2015} W.~Huang, K.~A. Gallivan, P.-A.~Absil, A Broyden class of quasi-Newton methods for Riemannian
optimization, \emph{SIAM J. Optim.} 25 (2015) 1660--1685.
\bibitem{huang2018} W.~Huang, P.-A.~Absil, K.~A. Gallivan, A Riemannian BFGS method without differentiated retraction
for nonconvex optimization problems, \emph{SIAM J. Optim.} 28 (2018) 470--495.
\bibitem{si2024} W.~Si, P.-A.~Absil, W.~Huang, R.~Jiang, S.~Vary, A Riemannian proximal Newton method,
\emph{SIAM J. Optim.} 34 (2024) 654--681.
\bibitem{liu2020} C.~Liu, N.~Boumal, Simple algorithms for optimization on Riemannian manifolds with constraints,
\emph{Appl. Math. Optim.} 82 (2020) 949--981.
\bibitem{gao2019} B.~Gao, X.~Liu, Y.-X.~Yuan, Parallelizable algorithms for optimization problems with orthogonality
constraints, \emph{SIAM J. Sci. Comput.} 41 (2019) A1949--A1983.
\bibitem{gao2018} B.~Gao, X.~Liu, X.~Chen, Y.-X.~Yuan, A new first-order algorithmic framework for optimization problems
with orthogonality constraints, \emph{SIAM J. Optim.} 28 (2018) 302--332.
\bibitem{li2021} X.~Li, S.~Chen, Z.~Deng, Q.~Qu, Z.~Zhu, A.~M.-C. So, Weakly convex optimization over Stiefel manifold
using Riemannian subgradient-type methods, \emph{SIAM J. Optim.} 31 (2021) 1605--1634.
\bibitem{chen2024} S.~Chen, S.~Ma, A.~M.-C. So, T.~Zhang, Nonsmooth optimization over the Stiefel manifold and beyond:
proximal gradient method and recent variants, \emph{SIAM Rev.} 66 (2024) 319--352.
\end{thebibliography}
\end{document}